\documentclass[]{interact}

\usepackage{epstopdf}
\usepackage[caption=false]{subfig}

\usepackage{url}
\usepackage{algorithm}
\usepackage{algpseudocode}

\usepackage[numbers,sort&compress]{natbib}
\bibpunct[, ]{[}{]}{,}{n}{,}{,}
\renewcommand\bibfont{\fontsize{10}{12}\selectfont}

\theoremstyle{plain}
\newtheorem{theorem}{Theorem}[section]
\newtheorem{lemma}[theorem]{Lemma}
\newtheorem{corollary}[theorem]{Corollary}
\newtheorem{proposition}[theorem]{Proposition}
\newtheorem{assumption}{Assumption}

\theoremstyle{definition}
\newtheorem{definition}[theorem]{Definition}

\theoremstyle{remark}
\newtheorem{remark}{Remark}

\DeclareMathOperator*{\argmin}{arg\,min}
\DeclareMathOperator{\prox}{prox}
\newcommand{\dom}{\operatorname{dom}}

\begin{document}


\title{A Derivative-Free Proximal Gradient Method with Adaptive Finite-Difference Control}

\author{
\name{Matteo Lapucci\textsuperscript{a}, Marco Sciandrone\textsuperscript{b} and Elisa Trasatti\textsuperscript{b}\thanks{CONTACT Elisa Trasatti. Email: elisa.trasatti@uniroma1.it}}
\affil{\textsuperscript{a}Department of Information Engineering, University of Florence, Via di Santa Marta, 3, 50139 Florence, Italy; \\\textsuperscript{b}Department of Computer, Control and Management Engineering, Sapienza University of Rome, Via Ariosto 25, Rome, 00185, Italy.}
}

\maketitle

\begin{abstract}
In this work, we consider the problem of minimizing an objective function given by the sum of a possibly nonconvex smooth function and a possibly nonsmooth convex function. We assume that the gradient of the smooth component is unavailable, while the proximal operator of the nonsmooth term can be evaluated. We focus on the framework of derivative-free proximal gradient methods. The proposed algorithm is based on a suitable combination of finite-difference gradient approximation techniques, with an adaptive discretization step, and line search strategies. In particular, it involves a joint management of the line search and the discretization stepsizes. We establish theoretical results concerning asymptotic convergence and complexity guarantees, matching those of recent related literature. We also present numerical results comparing the proposed algorithm with a general derivative-free method for nonsmooth optimization, showing that the proposed method could be beneficial in the considered setting.
\end{abstract}


\begin{amscode}
90C56; 90C30; 68Q25; 90C26
\end{amscode}

\section{Introduction}
We consider the optimization problem
\begin{equation}\label{eq:problem}
    \min_{x\in\mathbb{R}^n}\; F(x) =  f(x) + g(x),
\end{equation}
where $f:\mathbb{R}^n\to\mathbb{R}$ is continuously differentiable with Lipschitz continuous gradient, but possibly nonconvex, and $g:\mathbb{R}^n\to\mathbb{R}\cup\{+\infty\}$ is proper, closed and convex, but possibly nonsmooth. 
When $\nabla f$ is available, proximal gradient methods and their variants \cite{Beck2017, CombettesPesquet2011, FukushimaMine1981, ParikhBoyd2014} are the standard tool for problems of this form. We focus instead on the case where $\nabla f$ is not available, so that only function values of $f$ can be used, while $g$ is known and its proximal operator can be evaluated. 
A first possibility for solving this problem is to apply a derivative-free algorithm for nonsmooth optimization directly to $F$ (see, e.g., {\cite{abramson2009orthomads,audet2006mesh,fasano2014linesearch,gaudioso2024clustering,price2026nonsmooth}}). However, in this way we would not exploit the structure of the objective function and, specifically, the availability of the proximal operator. Therefore, we focus on an approach that appropriately combines derivative-free search strategies with the proximal operator. In particular, we approximate $\nabla f$ by finite differences and design a proximal gradient framework around this approximate gradient.
 
Proximal gradient methods alternate between a gradient descent step along the negative gradient of the smooth part of the objective function and a proximal step that handles the nonsmooth component. This strategy combines the simplicity of gradient-based optimization with the ability to efficiently address nonsmooth regularization terms.
We observe that the gradient step is simply an update in a local descent direction, not an inexact minimization of $f$, whereas the proximal step involves solving an auxiliary minimization problem.
Therefore, in the setting considered here, where the gradient of $f$ is assumed to be unavailable, it is reasonable to consider a finite-difference gradient approximation strategy, while ruling out the possibility of performing an inexact minimization of $f$ using a derivative-free direct-search method.
 
The literature on derivative-free methods based on finite-difference approximations is extensive. Without attempting a detailed review, which is beyond the scope of this work, we limit ourselves to highlighting some recent contributions. Shi et al.~\cite{Shi2023} showed that finite-difference methods are competitive with state-of-the-art model-based derivative-free solvers. A crucial aspect of these methods is the choice of the discretization parameter, and several recent works select it adaptively. Grapiglia~\cite{Grapiglia2023,Grapiglia2024} proposed quadratic regularization methods for smooth unconstrained problems where the finite-difference accuracy is adjusted together with the regularization parameter that controls the stepsize. Taminiau et al.~\cite{Taminiau2026} extended this idea to Riemannian optimization, adapting the finite-difference accuracy and the stepsize separately, without any knowledge of the Lipschitz constant of the gradient. Davar and Grapiglia~\cite{Davar2025SIAM} considered composite nonsmooth problems of the form $h(c(x))$ and proposed a finite-difference trust-region method where the accuracy of the Jacobian approximation is reduced together with the trust-region radius. In all these works, either the problem is smooth or the nonsmooth term is not handled through a proximal step.
 
However, as for proximal gradient methods based on finite-difference approximations, to the best of our knowledge the literature appears to be rather limited.
A paper indirectly related to the use of finite differences in proximal gradient methods is \cite{Bach2011}, where it is assumed that $f$ is convex, the gradient is subject to errors, and the subproblem involving the proximal operator can be even inexactly solved; convergence rate results are then established  under the assumption that gradient error converges to zero at a sufficiently fast rate.

A method could then be developed in which the source of gradient error lies in the finite-difference approximation. Convergence results would require the finite-difference stepsize to satisfy suitable conditions ensuring that the assumptions imposed on the gradient error are met. In practice, this would entail decreasing the finite-difference stepsize according to a rule of the form $\mathcal{O}(1/k^{1+\delta})$ with $\delta>0$. 

Other related works propose derivative-free methods for minimizing the sum of a smooth black-box function and a nonsmooth function with a computable proximal operator. Li et al.~\cite{Li2022} consider problems with additional functional constraints and propose an inexact augmented Lagrangian method with coordinate-wise finite-difference gradients. Liu et al.~\cite{Liu2025} propose a preconditioned proximal gradient method with finite-difference gradients and diagonal Hessian approximations, whose analysis requires a Lipschitz continuous Hessian, a proximal parameter depending on Lipschitz constants, and summable discretization parameters. Liu and Fan~\cite{Liu2026} propose a proximal Newton-type method with backtracking line search, whose complexity results require a discretization parameter bounded in terms of the target accuracy and of $L$.
In all these methods the discretization parameter is prescribed a priori.
 
In this paper we propose a derivative-free proximal gradient method that does not require any knowledge of the Lipschitz constant and does not impose a priori a decay rate on the discretization parameter.
The proposed method is based on a line search strategy \cite{Armijo1966}, where the search direction is obtained by combining a step along the negative approximate gradient with a proximal step. Suitable safeguards must be introduced, since we are not guaranteed beforehand whether the resulting direction is a descent direction for $F$ at the current point. This issue requires an appropriate adjustment of both the finite-difference stepsize and the line search interval. The joint management of these two parameters is arguably one of the main algorithmic contributions of the present work: in particular, the proposed approach involves inner iterations to adjust the discretization stepsize, which are coupled with the outcome of the line search.

For the proposed framework, we state both global convergence and complexity results.
Asymptotic convergence and finite-time convergence are treated separately, with significant differences in the management of the discretization stepsize. In the first case, the stepsize is required to converge to zero according to an arbitrary decay rule, thus allowing some flexibility in the update strategy. 
In the second case, the stepsize is not required to converge to zero but must satisfy some conditions related to the prescribed accuracy. The obtained iteration complexity bound $\mathcal{O}(\epsilon^{-2})$ and the  function evaluation bound $\mathcal{O}(n\epsilon^{-2})$ match those of recent related works. 

Finally, in a computational section, the performance of the proposed derivative-free proximal gradient method using finite differences is compared with that of a state-of-the-art algorithm for general derivative-free nonsmooth optimization, namely the latest release of \textsc{NOMAD} \cite{NOMAD}. The results of the extensive computational experience show the validity of the proposed approach.
 
This work is organized as follows. In Section~\ref{sec:problem_setting} we introduce the problem setting and recall known results concerning proximal operators. We present the proposed algorithmic framework in Section~\ref{sec:df_prox}, whose convergence and complexity properties are analyzed in Sections~\ref{sec:convergence} and~\ref{sec:complexity}, respectively. In Section~\ref{sec:num_exp} we report numerical experiments assessing the performance of the proposed method. Finally, Section~\ref{sec:conclusion} contains some concluding remarks.

\section{Problem setting}\label{sec:problem_setting}
As stated in the Introduction, we address problems of the form  \eqref{eq:problem}, where $f:\mathbb{R}^n\to \mathbb{R}$ is a continuously differentiable function for which we do not have analytical access to the gradient, and $g:\mathbb{R}^n\to \mathbb{R}\cup\{+\infty\}$ is a convex, possibly nonsmooth function.
In this section, we state the assumptions, recall the main definitions, and review some well-known theoretical results that will be used in the sequel.

We begin the discussion by listing a set of assumptions that we will consider satisfied for the remainder of the paper.
\begin{assumption}\label{ass:f}
The function $f: \mathbb{R}^n \to \mathbb{R}$ in \eqref{eq:problem} is $L$-smooth, i.e., $\nabla f$ is $L$-Lipschitz continuous. 
That is, there exists $L > 0$ such that 
$$ \|\nabla f(x) - \nabla f(y)\| \le L\|x - y\| \quad \forall x, y \in \mathbb{R}^n. $$
\end{assumption}

\begin{assumption}\label{ass:g}
The function $g: \mathbb{R}^n \to \mathbb{R} \cup \{+\infty\}$ in \eqref{eq:problem} is a proper, lower semicontinuous, and convex function.
\end{assumption}

\begin{assumption}\label{ass:bounded}
The objective function $F: \mathbb{R}^n \to \mathbb{R} \cup \{+\infty\}$ in \eqref{eq:problem} is bounded from below, i.e., $F^* = \inf_{x} F(x) > -\infty$.
\end{assumption}
\noindent

We now state the following standard definitions (see, e.g., \cite{Beck2017}).

\begin{definition}
    Let $g:\mathbb{R}^n\to \mathbb{R} \cup \{+\infty\}$ be a convex function. We call \textit{subdifferential} of $g$ at $x$, and denote it by $\partial g(x)$, the (possibly empty) set $$\partial g(x) = \{\xi\in\mathbb{R}^n\mid g(y)\ge g(x)+\xi^T(y-x) \;\forall\, y\in\mathbb{R}^n\}.$$
    Any vector $\xi\in\partial g(x)$ is referred to as a \textit{subgradient} of $g$ at $x$.
\end{definition}

\begin{definition}
    Given a convex function $g$ and a scalar $\alpha>0$, we denote as the \textit{proximal operator} associated with $g$ with step $\alpha$ the function
    $\operatorname{prox}_{\alpha g}:\mathbb{R}^n\to \mathbb{R}^n$ such that, for all $x\in\mathbb{R}^n$,
    \begin{equation}\label{eq:prox_subprob}
        \operatorname{prox}_{\alpha g}(x) = \argmin_{y\in\mathbb{R}^n} \left\{g(y) + \frac{1}{2\alpha}\|y-x\|^2\right\}.
    \end{equation}
\end{definition}

The following standard results will also be useful for the analysis carried out in this manuscript (again, see \cite{Beck2017} for reference).

\begin{lemma}\label{lemma:desc}
    Let $f:\mathbb{R}^n \to \mathbb{R}$ be $L$-smooth. Then, for all $x\in\mathbb{R}^n$ and all $d\in\mathbb{R}^n$, the following inequality holds:
    $$f(x+d)\le f(x)+\nabla f(x)^Td+\frac{L}{2}\|d\|^2.$$
    More precisely, the two-sided estimate
    \begin{equation}\label{eq:desc_two_sided}
        \left|f(x+d)-f(x)-\nabla f(x)^Td\right|\le\frac{L}{2}\|d\|^2
    \end{equation}
    holds for all $x,d\in\mathbb{R}^n$.
\end{lemma}

\begin{lemma}\label{lemma:co_subprob}
    Let $\alpha>0$. A point $z$ is an optimal solution of subproblem \eqref{eq:prox_subprob}, i.e., $z=\prox_{\alpha g}(x)$, if and only if $x-z\in \alpha \partial g(z)$.
\end{lemma}

\begin{lemma}\label{lemma:subdiff}
    Let $g:\mathbb{R}^n\to \mathbb{R}\cup\{+\infty\}$ be a convex function. A point $x^\star\in\mathbb{R}^n$ is a global minimizer of $g$ if and only if
    $0\in \partial g(x^\star).$ 
\end{lemma}

\begin{lemma}
    Let $g:\mathbb{R}^n\to \mathbb{R}\cup\{+\infty\}$ be a convex function, and let $\alpha>0$. Then, 
    \begin{itemize}
        \item for all $x\in\mathbb{R}^n$, $\operatorname{prox}_{\alpha g}(x)$ is unique, i.e., function $\operatorname{prox}_{\alpha g}$ is well defined;
        \item function $\operatorname{prox}_{\alpha g}$ is a nonexpansive operator, i.e., $\|\prox_{\alpha g}(u)-\prox_{\alpha g}(v)\|\le\|u-v\|$ for all $u,v\in\mathbb{R}^n$, and thus it is a continuous function. 
    \end{itemize}
    Moreover, $\prox_{\alpha g}(x)\in\dom g$ for every $x\in\mathbb{R}^n$.
\end{lemma}

It is useful to introduce, for an arbitrary vector $d\in\mathbb{R}^n$, the following notation:
\begin{equation}\label{eq:p_alpha_d}
    p_\alpha(x;d) := \prox_{\alpha g}(x-\alpha d)-x.
\end{equation}
In particular, we define $p_\alpha(x):=p_\alpha(x;\nabla f(x))$. Function $p_\alpha(x)$ is related to the following useful results.

\begin{corollary}
    Let $F:\mathbb{R}^n\to \mathbb{R}\cup\{+\infty\}$ be defined as in \eqref{eq:problem}, 
    and let $\alpha>0$. Then, the mapping $p_\alpha:\mathbb{R}^n\to \mathbb{R}^n$ is continuous. 
\end{corollary}

\begin{lemma}
    Let $F:\mathbb{R}^n\to \mathbb{R}\cup\{+\infty\}$ be defined as in \eqref{eq:problem}, 
    and let $\alpha>0$. If $x^\star\in\mathbb{R}^n$ is a minimizer of $F$, then $p_\alpha(x^\star) = 0.$ 
\end{lemma}

\begin{definition}\label{def:stationary}
    Let $F:\mathbb{R}^n\to \mathbb{R}\cup\{+\infty\}$ be defined as in \eqref{eq:problem}.
    Any point $\bar{x}\in\mathbb{R}^n$ such that $p_\alpha(\bar{x}) = 0$ is called a \textit{stationary point} of problem \eqref{eq:problem}.
\end{definition}

\begin{remark}
Definition~\ref{def:stationary} does not depend on the particular value of $\alpha>0$. Indeed, we can write
$$p_\alpha(\bar x)=0\iff \prox_{\alpha g}\big(\bar x-\alpha\nabla f(\bar x)\big)=\bar x\iff \big(\bar x-\alpha\nabla f(\bar x)\big)-\bar x\in\alpha\,\partial g(\bar x)\iff -\nabla f(\bar x)\in\partial g(\bar x),$$
where the last equivalence follows by dividing by $\alpha>0$. Hence $p_\alpha(\bar x)=0$ for some $\alpha>0$ if and only if it holds for every $\alpha>0$, and stationarity in the sense of Definition~\ref{def:stationary} coincides with the usual first-order condition $0\in\nabla f(\bar x)+\partial g(\bar x)$ for problem \eqref{eq:problem}. 
\end{remark}

\begin{lemma}
\label{lemma:desc_dir}
    Let $F:\mathbb{R}^n\to \mathbb{R}\cup\{+\infty\}$ be defined as in \eqref{eq:problem}. If $x\in\dom(g)$ is such that $p_\alpha(x)\neq 0$, then direction $d = p_\alpha(x)$ is a descent direction for $F$ at $x$.
\end{lemma}

\section{A derivative-free proximal method with adaptive finite differences} \label{sec:df_prox}
We are now ready to discuss a tailored algorithmic approach to tackle problem \eqref{eq:problem}.
As pointed out in Lemma \ref{lemma:desc_dir}, if $x$ is not a stationary point for $F$, then $p_\alpha(x)$ is a descent direction.
Therefore, if the gradient were available, a conceptual algorithm could be devised where iterations are carried out according to the update rule
\begin{equation}
    \label{eq:prox_grad_alg1}
    x_{k+1} = x_k+\lambda_kp_\alpha(x_k),
\end{equation}
where $\alpha>0$ is a constant and $\lambda_k$ is computed by means of an Armijo-type line search, i.e.,
\begin{gather}\label{eq:armijo_ls1}
    \lambda_k = \max_{i=0,1,\ldots}\{\lambda_0\beta^i\mid F(x_k+\lambda_0\beta^i p_\alpha(x_k))\le F(x_k) - \sigma \lambda_0\beta^i \|p_\alpha(x_k)\|^2  \},
\end{gather}
given constants $\sigma\in (0,\frac{1}{\alpha})$, $\beta\in (0,1)$ and $\lambda_0>0$.

Turning to the case where the gradient is not available, we can approximate it by finite differences to develop an analogous algorithmic framework.
More precisely,
we consider a direction $d_k$ defined as the forward finite-difference approximation of the gradient $\nabla f(x_k)$, i.e.
\begin{equation}\label{eq:dff_finite}
    (d_k)_i = \frac{f(x_k+h_ke_i)-f(x_k)}{h_k},\qquad i=1,\dots,n,
\end{equation}
where $h_k>0$ is the discretization step.

The basic idea could be that of employing
a line search strategy like (\ref{eq:armijo_ls1}) replacing
$p_\alpha(x_k)$ by $p_\alpha(x_k;d_k)$,
and defining a search interval for the stepsize.
However, we have no guarantee that the direction is a descent direction, and hence that the line search terminates. In order to prevent this issue, we introduce a further parameter, that we will denote by $l$, such that when the stepsize falls below this value, we declare the direction approximation not accurate.
Therefore, if the line search fails, it admits two possible causes:
\begin{itemize}
    \item the search direction is based on an inaccurate gradient approximation, suggesting that the discretization step should be reduced;
    \item the line search was terminated too early, suggesting that the minimum stepsize defining the search interval should be reduced.
\end{itemize}

Since the available information does not allow us to distinguish between these two cases, we need to suitably combine two separate searches: one with respect to the discretization stepsize and the other with respect to the lower bound of the line search stepsize.

Accordingly, at each outer iteration $k$ the algorithm (whose scheme is reported in Algorithm~\ref{alg:PAFiD-LS}) maintains two quantities that are updated along the inner iterations (indexed by the counter $j$):
\begin{itemize}
    \item the discretization step $\rho_j$, used to compute the finite-difference approximation $d_j$ and the corresponding direction $p_\alpha(x_k;d_j)$. It is initialized as $\rho_0=h_k$ (where $\{h_k\}$ is a suitable sequence of values)  and reduced by a factor $\eta\in(0,1)$ after each failure of the line search;
    \item the lower bound $l_j$ on the stepsize, below which the line search is declared failed. It is initialized as $l_0$ with an arbitrary value from a fixed interval $[l_{\min},l_\text{max}]$ and reduced by a factor $\gamma\in(0,1)$ after each failure of the line search.
\end{itemize}

\begin{algorithm}[htbp]

\caption{\textsc{PAFiD-LS}: proximal adaptive finite-difference method with line search}
\label{alg:PAFiD-LS}
\begin{algorithmic}[1]

\Require $\alpha>0$, $\sigma\in(0,1/\alpha)$, $\beta\in(0,1)$, $\gamma\in(0,1)$, $\eta\in(0,1)$, $\lambda_0>l_{\max}\geq l_{\min}>0$, $h_0>0$, $x_0\in\dom g$

\State $k\leftarrow0$
\While{the stopping criterion is not satisfied} \Comment{outer loop}
    \State $j\leftarrow 0$, \quad $\mathit{accepted}\leftarrow\text{false}$
    \State $\rho_0\leftarrow h_k$, \;\; \text{ choose } $l_0\in[l_{\min},l_\text{max}]$ \label{step:l0}
    \While{$\mathit{accepted}=\text{false}$} \Comment{inner loop}
        \State $(p_j,d_j)\leftarrow\textsc{Search Direction}(x_k,\rho_j)$
        \State choose $\lambda\in [\max\{l_j,l_{\min}\},\lambda_0]$ \label{step:lambda_start}
        \While{$\lambda\geq l_j$ \textbf{and} $F(x_k+\lambda p_j)>F(x_k)-\sigma\lambda\|p_j\|^2$}
            \State $\lambda\leftarrow\beta\lambda$
            \Comment{backtracking}
        \EndWhile
        \If{$\lambda\geq l_j$}
            \State $\mathit{accepted}\leftarrow\text{true}$ 
        \Else
            \State $\rho_{j+1}\leftarrow\eta\rho_j$, \quad $l_{j+1}\leftarrow\gamma l_j$ \Comment{the line search failed}
            \State $j\leftarrow j+1$
        \EndIf
    \EndWhile
    \State $p_k\leftarrow p_j, \quad d_k\leftarrow d_j, \quad \rho_k\leftarrow \eta^jh_k$
    \State $\lambda_k\leftarrow\lambda$, \quad $x_{k+1}\leftarrow x_k+\lambda_kp_k$
    \State choose $h_{k+1}\leq h_0$
    \Comment{initial discretization step for iteration $k+1$}
    \State $k\leftarrow k+1$
\EndWhile

\end{algorithmic}
\end{algorithm}

Each inner iteration thus computes a new direction with the current value of $\rho_j$ (with the subprocedure reported in Algorithm \ref{alg:search_direction}) and performs a backtracking line search, which stops either when the trial stepsize falls below $l_j$ or when the Armijo-type condition is satisfied. 
In the latter case the outer iteration is successfully completed; in the former case $\rho$ and $l$ are reduced and a new inner iteration is performed. 

\begin{algorithm}[htbp]
\caption{\textsc{Search Direction}$(x,\rho)$}
\label{alg:search_direction}
\begin{algorithmic}[1]

\Require $\alpha>0$
\State compute $d$ by $[d]_i\leftarrow\dfrac{f(x+\rho e_i)-f(x)}{\rho}$, \ $i=1,\dots,n$
\State $p\leftarrow\operatorname{prox}_{\alpha g}(x-\alpha d)-x$
\State \Return $(p,d)$
\end{algorithmic}
\end{algorithm}

Remarkably, the initial values $h_k$ at the outer iterations will only be required to satisfy the conditions 
\begin{equation}\label{eq:h_cond}
h_k>0 \quad\text{for all } k, \qquad \lim_{k\to\infty}h_k=0,
\end{equation}
which guarantee that the gradient approximation error vanishes along the iterations, and any sequence satisfying \eqref{eq:h_cond} is admissible. Within each iteration, instead, the reductions of $\rho$ adapt the accuracy of the approximation to the local behaviour of the problem at the current iterate. 
Note that if the Lipschitz constant $L$ were known, the lower bound on the stepsize could be chosen on the basis of an explicit bound. Since this bound is not available in the setting considered here, the lower bound is adjusted adaptively.
 
Summarizing, the proximal type method we consider carries out updates according to the update rule
\begin{equation}
    \label{eq:prox_grad_alg}
    x_{k+1} = x_k+\lambda_kp_\alpha(x_k;d_k),
\end{equation}
where $\alpha>0$ is a constant, and both
$\lambda_k$ and $p_\alpha(x_k;d_k)$ are produced by the inner iterations and satisfy the Armijo rule
\begin{equation}\label{eq:armijo_ls}
    \lambda_k = \max_{i=0,1,\ldots}\{\lambda_\text{start}\beta^i\mid F(x_k+\lambda_\text{start}\beta^i p_\alpha(x_k;d_k))\le F(x_k) - \sigma \lambda_\text{start}\beta^i \|p_\alpha(x_k;d_k)\|^2  \},
\end{equation}
with $\sigma\in (0,\frac{1}{\alpha})$, $\beta\in (0,1)$ and $\lambda_\text{start}>0$ denoting the first tentative stepsize, arbitrarily chosen in such a way that it is not larger than an upper bound $\lambda_0$ and not smaller than either the current value $l$ or $l_{\min}$. Of course, smart choices for both $\lambda_\text{start}$ at step \ref{step:lambda_start} and $l_0$ at step \ref{step:l0} will be crucial for actual computational efficiency.

\section{Asymptotic convergence}\label{sec:convergence}
We establish now the convergence properties of Algorithm~\ref{alg:PAFiD-LS}. We shall start the discussion recalling a useful lemma providing a bound on the finite-difference error. \begin{lemma}\label{lemma:fd_error}
Let Assumption~\ref{ass:f} hold, let $x\in\mathbb{R}^n$ and $h>0$, and let $d\in\mathbb{R}^n$ be defined by
$$d_i = \frac{f(x+he_i)-f(x)}{h}.$$
Then, if we denote $E=d-\nabla f(x)$ and $M=\frac{1}{2}L\sqrt{n}$, the bound $\|E\| \le  Mh$ is always satisfied.
\end{lemma}

Although $M$ is unknown, the error decreases linearly with the discretization step. Hence, whenever the algorithm reduces $h$ sufficiently, the finite-difference approximation attains any prescribed accuracy.
\par\medskip
We can now start the analysis stating results that concern the relationship between $p_\alpha(x)$ and $p_\alpha (x;d_h)$ defined in \eqref{eq:p_alpha_d}, where $d_h$ is the finite-difference approximation of the gradient computed using a discretization step equal to $h$.
\begin{proposition}
\label{prop:approx_direction_away_zero}
Let $\bar{x}$ be a nonstationary point, i.e., $\|p_\alpha(\bar{x})\|\ge c$ for some $c>0$. Then there exist a neighbourhood $\mathcal{U}$ of $\bar{x}$ and $\bar{h}>0$ such that
\begin{equation*}
    \|p_\alpha (x;d_h)\|\ge \frac{c}{4}>0
\end{equation*}
for every $x\in\mathcal{U}$ and every $h\in(0,\bar{h}]$.
\end{proposition}
\begin{proof}
Since the mapping $x\mapsto p_\alpha(x) = \operatorname{prox}_{\alpha g} \bigl(x-\alpha\nabla f(x)\bigr)-x$
is continuous and $\|p_\alpha(\bar{x})\|\geq c$, there exists a neighbourhood $\mathcal{U}$ of $\bar{x}$ such that $\|p_\alpha(x)\|\ge \frac{c}{2}$ for all $x\in\mathcal{U}.$
Then, by the nonexpansiveness of the proximal operator,
\begin{align*}
\|p_\alpha (x;d_h)-p_\alpha(x)\| &=
\left\| \operatorname{prox}_{\alpha g} \bigl(x-\alpha d_h(x)\bigr) - \operatorname{prox}_{\alpha g} \bigl(x-\alpha\nabla f(x)\bigr) \right\|\\
&\le \alpha\|d_h(x)-\nabla f(x)\|\\
&\le \alpha Mh.
\end{align*}
Hence, by the reverse triangle inequality,
\begin{equation}\label{eq:approx_direction_lower_bound}
\|p_\alpha (x;d_h)\| \ge \|p_\alpha(x)\|-\alpha Mh \ge \frac{c}{2}-\alpha Mh.
\end{equation}
We can now choose 
\begin{equation}\label{eq:rho_bar}
    \bar{h}=\frac{c}{4\alpha M}.
\end{equation}
Then, for every $h\le\bar{h}$, we have $\alpha Mh\le\frac{c}{4}$.
Therefore, from~\eqref{eq:approx_direction_lower_bound}, for every $x\in\mathcal{U}$, we can conclude that $\|p_\alpha (x;d_h)\| \ge \frac{c}{2}-\frac{c}{4} = \frac{c}{4}>0.$
\end{proof}

\begin{corollary}\label{pjk}
Let the sequence $\{x_k\}$ be generated by Algorithm \ref{alg:PAFiD-LS} and let $x_k$ be such that $\|p_\alpha(x_k)\|\ge c$ for some $c>0$. Then there exists an index $\bar j$ such that 
 $$ \|p_\alpha(x_k;d_{\rho_j})\|\ge\frac{c}{4}>0 \qquad\text{for all } j\ge\bar j.$$
\end{corollary}
\begin{proof}
Applying Proposition~\ref{prop:approx_direction_away_zero} with $\bar x=x_k$, we obtain $\bar h>0$ such that $\|p_\alpha(x_k;d_h)\|\ge c/4$ for every $h\in(0,\bar h]$. Since $\rho_j\to0$ as $j\to\infty$, there exists $\bar j$ such that $\rho_j\in(0,\bar h]$ for all $j\ge\bar j$, and the result follows.
\end{proof}

We now establish the correctness of the line search procedure by proving that \eqref{eq:armijo_ls} is well defined, namely, that the number of backtracks is finite and the Armijo search produces a valid stepsize after finitely many iterations. We first state a general inequality valid for any function $g$ satisfying Assumption \ref{ass:g} and for any direction $d\in \mathbb{R}^n$.
\begin{lemma}\label{lemma:g_ineq}
Let $x_k\in\dom g$ and $d_k\in\mathbb{R}^n$. Furthermore, let $\tilde{x}_{k+1} = \operatorname{prox}_{\alpha g}(x_k - \alpha d_k)$ and let $p_\alpha(x_k;d_k)=\tilde{x}_{k+1}-x_k$ be as in \eqref{eq:p_alpha_d}. Then the following inequality holds:
\begin{equation}
    g(\tilde{x}_{k+1}) - g(x_k) \le - d_k^T p_\alpha(x_k;d_k) - \frac{1}{\alpha}\|p_\alpha(x_k;d_k)\|^2.
\end{equation}
\end{lemma}
\begin{proof}
By Lemma \ref{lemma:co_subprob}, we have
$$\tilde{x}_{k+1} = \operatorname{prox}_{\alpha g}(x_k - \alpha d_k) \quad \Longleftrightarrow \quad  0 \in \partial g(\tilde{x}_{k+1}) + \frac{1}{\alpha}(\tilde{x}_{k+1} - x_k + \alpha d_k). $$
Since $p_\alpha(x_k;d_k) = \tilde{x}_{k+1} - x_k$, we obtain
$$0 \in \partial g(\tilde{x}_{k+1}) + \frac{1}{\alpha}p_\alpha(x_k;d_k) + d_k,$$
and equivalently
$$ - d_k -\frac{1}{\alpha}p_\alpha(x_k;d_k) \in \partial g(\tilde{x}_{k+1}).$$
Then, there exists a subgradient $\xi \in \partial g(\tilde{x}_{k+1})$ such that
$ \xi = -d_k - \frac{1}{\alpha}p_\alpha(x_k;d_k). $
By the definition of the subgradient for the convex function $g$, we have
$$ g(x_k) \geq g(\tilde{x}_{k+1}) +  \xi^T (x_k - \tilde{x}_{k+1}). $$
Substituting $x_k - \tilde{x}_{k+1} = -p_\alpha(x_k;d_k)$ and the expression for $\xi$, we get
\begin{align*}
   g(x_k) &\ge g(\tilde{x}_{k+1})  + (d_k + \frac{1}{\alpha}p_\alpha(x_k;d_k))^T p_\alpha(x_k;d_k)
   \\&=g(\tilde{x}_{k+1}) + d_k^T p_\alpha(x_k;d_k)  + \frac{1}{\alpha}\|p_\alpha(x_k;d_k)\|^2. 
\end{align*}
Rearranging the terms we get the desired inequality.

\end{proof}

\begin{proposition}
\label{prop:linesearch_termination}
Let the sequence $\{x_k\}$ be generated by Algorithm \ref{alg:PAFiD-LS}, let $\alpha>0$ and $\sigma\in\left(0,\frac{1}{\alpha}\right)$. Let $x_k$ be a vector that satisfies $p_\alpha(x_k)\neq0$. Then the following statements hold.

\begin{enumerate}

    \item For every $j$ such that $p_\alpha(x_k;d_j^k)\neq0$
    and every $\lambda\in(0,1]$, the Armijo-type condition
    \begin{equation}\label{eq:armijo}
        F(x_k+\lambda p_\alpha(x_k;d_j^k)) \leq F(x_k) - \sigma\lambda\|p_\alpha(x_k;d_j^k)\|^2
    \end{equation}
    is guaranteed whenever
    \begin{equation}\label{eq:sufficient_rho_lambda}
        \left(\frac{1}{\alpha}-\sigma - \frac{L\lambda}{2}\right) \|p_\alpha(x_k;d_j^k)\| \geq M\rho_j^k.
    \end{equation}

    \item There exist $\hat{j}\in\mathbb{N}$ and $\hat{\lambda}>0$ such that, for every
    $j\geq\hat{j}$ and every
    $\lambda\in(0,\hat{\lambda}]$,
    condition~\eqref{eq:armijo} holds.

    Consequently, for $j$ sufficiently large, the
    backtracking line search terminates after finitely many
    reductions of $\lambda$.

\end{enumerate}
\end{proposition}

\begin{proof}
Let $\tilde{x}_j^k:=\prox_{\alpha g}(x_k-\alpha d_j^k)$ and $p_j^k :=p_\alpha(x_k;d_j^k) = \tilde{x}_j^k-x_k$. By the $L$-Lipschitz continuity of $\nabla f$, Lemma \ref{lemma:desc}  gives
\begin{equation*}
    f(x_k+\lambda p_j^k)\leq f(x_k) + \lambda \nabla f(x_k)^T p_j^k + \frac{L}{2}\lambda^2 \|p_j^k\|^2.
\end{equation*}
Since $\nabla f(x_k)=d_j^k-E_j^k$, where $E_j^k$ denotes the gradient approximation error introduced in Lemma~\ref{lemma:fd_error}, we can rewrite
\begin{equation} \label{eq:f_with_error}
    f(x_k+\lambda p_j^k) \leq\; f(x_k) + \lambda(d_j^k)^T p_j^k - \lambda(E_j^k)^T p_j^k + \frac{L}{2}\lambda^2 \|p_j^k\|^2.
\end{equation}
Moreover, $x_k+\lambda p_j^k = (1-\lambda)x_k+\lambda\tilde{x}_j^k.$
Hence, by the convexity of $g$, for $\lambda\in(0,1]$,
\begin{equation}\label{eq:g_convex_combination}
    g(x_k+\lambda p_j^k)\leq (1-\lambda)g(x_k) + \lambda g(\tilde{x}_j^k) =
    g(x_k) + \lambda \left( g(\tilde{x}_j^k)-g(x_k) \right).
\end{equation}
Lemma~\ref{lemma:g_ineq} gives
\begin{equation*}
    g(\tilde{x}_j^k)-g(x_k) \leq -(d_j^k)^T p_j^k - \frac{1}{\alpha}\|p_j^k\|^2.
\end{equation*}
Combining this inequality with \eqref{eq:g_convex_combination} and then adding the result to \eqref{eq:f_with_error}, the terms involving $(d_j^k)^T p_j^k$ cancel, and we obtain
\begin{equation*}
    F(x_k+\lambda p_j^k)\leq\;F(x_k) - \frac{\lambda}{\alpha}\|p_j^k\|^2 + \frac{L}{2}\lambda^2\|p_j^k\|^2 - \lambda(E_j^k)^T p_j^k.
\end{equation*}
By the Cauchy-Schwarz inequality and Lemma~\ref{lemma:fd_error},
\begin{equation*}
    -(E_j^k)^T p_j^k \leq \|E_j^k\|\|p_j^k\| \leq M\rho_j^k\|p_j^k\|.
\end{equation*}
Therefore,
\begin{equation*}
    F(x_k+\lambda p_j^k) \leq F(x_k) - \lambda \left( \frac{1}{\alpha} - \frac{L\lambda}{2} \right) \|p_j^k\|^2 + \lambda M\rho_j^k\|p_j^k\|.
\end{equation*}
Hence, the sufficient decrease condition \eqref{eq:armijo} is guaranteed whenever
\begin{equation*}
    -\lambda \left(\frac{1}{\alpha}-\frac{L\lambda}{2}\right)\|p_j^k\|^2+\lambda M\rho_j^k\|p_j^k\|\leq-\sigma\lambda\|p_j^k\|^2.
\end{equation*}
Since $p_j^k\neq0$, division by $\lambda\|p_j^k\|>0$ yields
\begin{equation*}
    \left(\frac{1}{\alpha}-\sigma-\frac{L\lambda}{2}\right)\|p_j^k\|\geq M\rho_j^k,
\end{equation*}
which proves the first statement.

We now prove the second statement. Since $\sigma\in\left(0,\frac{1}{\alpha}\right)$, there exists $\hat\lambda>0$ such that, for every $\lambda\in(0,\hat{\lambda}]$, $\frac{1}{\alpha} - \sigma - \frac{L\lambda}{2} >0.$
In particular, it is ensured by choosing $\lambda < \frac{2}{L}\left( \frac{1}{\alpha}- \sigma \right).$
We therefore set 
\begin{equation}\label{eq:lam_hat}
    \hat{\lambda} = \min \left\{\frac{1}{L}\left( \frac{1}{\alpha}- \sigma \right),1\right\}.
\end{equation}
\par \medskip\noindent
By Corollary~\ref{pjk}, $\|p_j^k\|>c_1$ for $j$ sufficiently large and for some $c_1>0$.
Moreover, since $\rho_j^k\to0$ as $j\to\infty$, there exists $j_\rho\in \mathbb{N}$ such that, for all $j\geq j_\rho$, condition~\eqref{eq:sufficient_rho_lambda} is satisfied for every $\lambda\in(0,\hat{\lambda}]$.
Since $l_j^k\to0$ as $j\to\infty$, there exists $j_l\in \mathbb{N}$ such that, for all $j\geq j_l$, 
\begin{equation*}
    l_j^k<\beta \hat\lambda, \qquad \beta\in(0,1).    
\end{equation*}
Hence, for $j\geq\max\{j_\rho,j_l\}$, the backtracking procedure generates a decreasing sequence of trial stepsizes, with each reduction obtained by multiplying the current stepsize by $\beta\in(0,1)$, and after finitely many backtracking steps, $\lambda$ becomes smaller than $\hat{\lambda}$ and lies in $[\beta\hat\lambda,\hat\lambda]$. Hence, it satisfies
\begin{equation*}
0<l_j^k<\beta \hat{\lambda}\leq\lambda\leq\hat{\lambda}.
\end{equation*}
Therefore, the line search accepts a positive stepsize after finitely many backtracking steps.
\end{proof}

\begin{theorem}\label{thm:global_convergence}
Let $\{x_k\}$ be the sequence generated by Algorithm~\ref{alg:PAFiD-LS}, assuming that $h_k>0$ for all $k$ and $h_k\to0.$
Every accumulation point of $\{x_k\}$ is a stationary point of $F$. 
\end{theorem}

\begin{proof}
Let $\bar{x}$ be an accumulation point of $\{x_k\}$. Then there exists an infinite index set $K\subseteq\{0,1,\dots \}$ such that
\begin{equation*}
\lim_{\substack{k\to\infty\\k\in K}}x_k=\bar{x}.
\end{equation*}
By contradiction, assume that $\bar{x}$ is not stationary, i.e., $p_\alpha(\bar{x})\neq 0.$
Since $h_k\to 0$ by assumption, we have $\rho_k=\eta^jh_k\to0$. Then there exists $k_1$ such that, for every $k\in K$ with $k\geq k_1$, we have $\rho_k<\bar{h}$,  where $\bar{h}$ is defined in~\eqref{eq:rho_bar}. Moreover, since $x_k\to\bar{x}$ along $k\in K$ as $k\to\infty$, by Proposition~\ref{prop:approx_direction_away_zero}, there exists $c_1>0$ such that
\begin{equation}\label{false1}
\|p_k\|\ge c_1 >0,
\end{equation}
where $p_k := p_\alpha(x_k;d_k)$. 
By the definition of $\hat\lambda$ as in \eqref{eq:lam_hat}, every $\lambda\in(0,\hat\lambda]$ satisfies $\frac{L\lambda}{2}\le\frac12\left(\frac1\alpha-\sigma\right)$. Therefore, since $\rho_k\to0$, for every $\lambda\in(0,\hat\lambda]$ and $k$ sufficiently large,
\begin{equation*}
    M\rho_k\le \frac{1}{2}\left(\frac{1}{\alpha}-\sigma\right)\|p_k\|\leq  \left(\frac{1}{\alpha}-\sigma - \frac{L\lambda}{2}\right) \|p_k\|,
\end{equation*}
that is, condition~\eqref{eq:sufficient_rho_lambda} holds. By the first statement of Proposition~\ref{prop:linesearch_termination}, condition~\eqref{eq:armijo} is then satisfied by every $\lambda\in(0,\hat\lambda]$, so that any stepsize rejected by the backtracking must be larger than $\hat\lambda$. Hence, since the starting stepsize by definition is larger or equal than the constant $l_{\min}$,  
\begin{equation*}
\lambda_k\ge \min\{\beta\hat \lambda,l_{\min}\}>0 . 
\end{equation*}
We can therefore write, for all $k\in K$ sufficiently large,
\begin{equation*}
F(x_k+\lambda_k p_k) \leq F(x_k)-\sigma\lambda_k\|p_k\|^2\le F(x_k)-\sigma \min\{\beta\hat\lambda,l_{\min}\} \|p_k\|^2.
\end{equation*}
Taking the limits for $k\in K$ and $k\to\infty$, since $F(x_k)$ is monotonically decreasing and bounded from below by Assumption \ref{ass:bounded}, we obtain
$$
\lim_{\substack{k\to\infty\\k\in K}}\|p_k\|=0,
$$
and this contradicts \eqref{false1}.
\end{proof}

\begin{proposition}\label{prop:pk_to_zero}
Let $\{x_k\}$ be the sequence generated by Algorithm~\ref{alg:PAFiD-LS}, with $h_k\to0$. Then
\begin{equation*}
\lim_{k\to\infty}\|p_k\|=0 .
\end{equation*}
Consequently, for every $\epsilon_t>0$, the stopping test $\|p_k\|\le\epsilon_t$ is satisfied after a finite number of iterations.
\end{proposition}

\begin{proof}
    Assume by contradiction that the claim is false, i.e., there exists an infinite subsequence $K$ such that there exists $\epsilon>0$ such that $\|p_k\|\ge \epsilon$ for all $k\in K$. Then we can take the same exact reasoning as in the proof of Theorem \ref{thm:global_convergence} after equation \eqref{false1} restricted to the subsequence $K$ to prove the result.
\end{proof}

The above result is important because $\{\|p_k\|\}$ is the sequence that we can monitor in a stopping condition; the guarantee that $p_k\to 0$ ensures that a stopping criterion based on $\|p_k\|\le C\epsilon$ would be met in a finite number of iterations for any $\epsilon>0$.

\section{Complexity analysis}\label{sec:complexity}
To obtain complexity results, we need to impose additional conditions on the discretization stepsize, that must be related to the target accuracy $\epsilon>0$.  We are interested in establishing an upper bound on the number of iterations required for $\|p_\alpha(x_k)\|$ to become
less than or equal to $\epsilon$, but we have access only to the approximate direction $p_k = p_\alpha(x_k;d_k)$. For this analysis, we need to state some additional assumptions that will be implicitly assumed to hold from here onwards:
\begin{itemize}
    \item First we assume that, as the desired accuracy threshold decreases, the initial discretization step scales accordingly, so that the condition
\begin{equation}\label{eq:bound_h0}
h_0 \leq \frac{C\epsilon}{\sqrt{n}},
\end{equation}
holds for some constant $C>0$. 
\item We need further conditions on the produced discretization stepsize $\rho_k$. Indeed, we know from \eqref{eq:approx_direction_lower_bound} that
\begin{equation*}
    \epsilon < \|p_\alpha(x_k)\| \leq \|p_k\| + \alpha M \rho_k.
\end{equation*}
Note that the direction $p_k$ itself depends on $\rho_k$, and that we need $\|p_\alpha(x_k)\| > \epsilon$ to imply that $\|p_k\| > C_1 \epsilon$, for some constant $C_1$. This is crucial to establish a connection between the unobserved sequence $\{\|p_\alpha(x_k)\|\}$ and the known sequence $\{\|p_k\|\}$ that we can monitor in a stopping criterion.
Taking this into account, together with the previous inequality, we are essentially requiring that
$\rho_k \leq c_r \|p_k\|$, so that $\|p_\alpha(x_k)\|\le (1+c_r\alpha M)\|p_k\|$.  Specifically, we will be choosing $c_r = \frac{c'}{\sqrt{n}}$.
To this end, we need to modify the procedure for computing the direction $p_k$ so as to ensure that the last inequality holds.
Therefore, we replace Algorithm~\ref{alg:search_direction} with Algorithm \ref{alg:refinement}.
\end{itemize}
If we want $\|p_\alpha(x_k)\|\le \epsilon$, we just need to require $\|p_k\|\le \frac{\epsilon}{1+c_r\alpha M}$. We know from Proposition \ref{prop:pk_to_zero} that $\|p_k\|\to 0$ and thus it will go below that threshold in a finite number of iterations.

\begin{algorithm}[H]
\caption{\textsc{Refined Search Direction}{$(x,\rho)$}}
\label{alg:refinement}
\begin{algorithmic}[1]

\Require $\alpha>0$, $c_r>0$, $\eta\in(0,1)$

\State compute $d$ by $[d]_i\leftarrow\dfrac{f(x+\rho e_i)-f(x)}{\rho}$, \ $i=1,\dots,n$
\State $p\leftarrow\operatorname{prox}_{\alpha g}(x-\alpha d)-x$
\While{$\rho>c_r\|p\|$} 
    \State $\rho\leftarrow\eta\rho$
    \State compute $d$ by $[d]_i\leftarrow\dfrac{f(x+\rho e_i)-f(x)}{\rho}$, \ $i=1,\dots,n$
    \State $p\leftarrow\operatorname{prox}_{\alpha g}(x-\alpha d)-x$
\EndWhile
\State \Return $(p,\rho,d)$
\end{algorithmic}
\end{algorithm}

We now show that Algorithm~\ref{alg:refinement} is well defined at every nonstationary point, i.e., that its while loop terminates after a finite number of iterations whenever $p_\alpha(x)\neq 0$.
\begin{proposition}\label{prop:critical_ensures}
Let $x\in\dom g$ with $p_\alpha(x)\neq0$. Then Algorithm~\ref{alg:refinement} terminates after finitely many reductions and returns a pair $(p_\alpha (x;d),\rho)$ such that 
\begin{equation}\label{eq:condition_critic}
    0<\rho\le c_r\|p_\alpha (x;d)\| .
\end{equation}
\end{proposition}

\begin{proof}
By Lemma~\ref{lemma:fd_error} and the nonexpansiveness of the proximal operator, we have
\begin{equation*}
\|p_\alpha(x;d)\|\ge\|p_\alpha(x)\|-\alpha M\rho .
\end{equation*}
Hence the test $\rho\le c_r\|p_\alpha(x;d)\|$ is certainly satisfied if 
\begin{equation*}
\rho\le c_r\bigl(\|p_\alpha(x)\|-\alpha M\rho\bigr).
\end{equation*}
This condition is equivalent to
\begin{equation}\label{eq:rho_tilde}
\rho\le\tilde\rho(x):=\frac{c_r\|p_\alpha(x)\|}{1+\alpha Mc_r},
\end{equation}
with $\tilde\rho(x)>0$ because $p_\alpha(x)\neq0$.
Since each reduction multiplies $\rho$ by $\eta\in(0,1)$, after finitely many reductions we have $\rho\le\tilde\rho(x)$, and the test is satisfied. Hence the algorithm terminates after finitely many
reductions. 
\end{proof}

We now establish worst-case complexity bounds for Algorithm~\ref{alg:PAFiD-LS}, both in terms of the number of iterations and in terms of the number of function evaluations required to reach an $\epsilon$-stationary point.

We first prove that for each iteration $k$ such that $\|p_\alpha(x_k)\|>\epsilon$, we have that $\lambda_k$ is bounded from below.

\begin{lemma}\label{lem:acceptance_region}
Let $\epsilon>0$ and let $\hat\rho =\frac{2\delta\epsilon}{L(1+\alpha \delta)\sqrt{n}}>0$, with $\delta= \frac12\left(\frac1\alpha-\sigma\right)$. Then, for any $x\in\mathbb{R}^n$ satisfying $\|p_\alpha(x)\|>\epsilon$, the Armijo condition~\eqref{eq:armijo} is satisfied by any stepsize $\lambda\le \hat\lambda = \min\bigl\{\frac1L\bigl(\frac1\alpha-\sigma\bigr),1\bigr\}$, whenever $\rho\le\hat\rho$. 
\end{lemma}

\begin{proof}
The first statement of Proposition~\ref{prop:linesearch_termination} ensures that condition~\eqref{eq:armijo} holds for every $\lambda\in(0,\hat\lambda]$ whenever
\begin{equation}\label{eq:rho_suff_9}
M\rho\le\frac12\left(\frac1\alpha-\sigma\right)\|p_\alpha (x;d)\| .
\end{equation}
Let $ \delta := \frac12\left(\frac1\alpha-\sigma\right).$
By the nonexpansiveness of the proximal operator and Lemma~\ref{lemma:fd_error}, $\|p_\alpha(x)\|\le\|p_\alpha (x;d)\|+\alpha M\rho$. 
Hence,
\begin{equation*}
\|p_\alpha (x;d)\|\ge\|p_\alpha(x)\| - \alpha M \rho > \epsilon - \alpha M \rho.
\end{equation*}
Therefore, since $\delta(\epsilon - \alpha M \rho)<\delta\|p_\alpha(x;d)\|$, condition \eqref{eq:rho_suff_9} is certainly guaranteed if $M\rho\le\delta(\epsilon - \alpha M \rho)$, that is, whenever $\rho\le\hat\rho:=\frac{\delta\epsilon}{M(1+\alpha \delta)}.$
Using $M=\frac{L\sqrt{n}}{2}$, we obtain
\begin{equation*}
    \hat\rho=\frac{2\delta\epsilon}{L(1+\alpha \delta)\sqrt{n}}.
\end{equation*}
\end{proof}

Lemma~\ref{lem:acceptance_region} guarantees that sufficiently small stepsizes are accepted once the discretization step is small enough. However, the backtracking procedure is allowed to test such stepsizes only if the lower threshold is sufficiently small. The next proposition shows that both quantities become small enough after a finite number of failures.

\begin{proposition}\label{prop:interval}
    Let $\epsilon>0$. Then, for every iteration $k$ in Algorithm \ref{alg:PAFiD-LS} satisfying $\|p_\alpha(x_k)\|>\epsilon$, we have $\rho_{j^*}\le \hat{\rho}$ and $l_{j^*}\le \beta \hat{\lambda}$ with $\hat \lambda$ defined in \eqref{eq:lam_hat},
    where $$j^*= \max\{j_\rho^*,j_l^*\},\quad j_\rho^*=\max\left\{0,\left\lceil\log_{1/\eta}{\frac{h_0}{\hat{\rho}}} \right\rceil\right\},\quad j_l^*=\max\left\{0,\left\lceil\log_{1/\gamma}{\frac{l_{\max}}{\beta\hat\lambda}}\right\rceil\right\}.$$
\end{proposition}

\begin{proof}
Fix an iteration $k$ such that $\|p_\alpha(x_k)\|>\epsilon$ and consider its inner iterations indexed by $j$. Within iteration $k$, the discretization step starts at $h_k\le h_0$, is never increased, and is multiplied by $\eta\in(0,1)$ after each failure, while the lower threshold on the stepsize starts at $l_0\in [l_{\min}, l_{\max}]$ and is multiplied by $\gamma\in(0,1)$ after each failure. Hence, after $j$ failures,
\begin{equation*}
\rho_j\le h_0\eta^j
\qquad\text{and}\qquad
l_j \leq l_{\max}\gamma^j .
\end{equation*}
The condition on the discretization step is guaranteed as soon as
\begin{equation*}
h_0\eta^j\le\hat\rho
\iff
j\ge\log_{1/\eta}\frac{h_0}{\hat\rho},
\end{equation*}
that is, for every $j\ge j_\rho^*:=\max\bigl\{0,\bigl\lceil\log_{1/\eta}\frac{h_0}{\hat\rho}\bigr\rceil\bigr\}$. Similarly, the condition on the threshold holds as soon as
\begin{equation*}
l_{\max}\gamma^j\le\beta\hat\lambda
\iff
j\ge\log_{1/\gamma}\frac{l_{\max}}{\beta\hat\lambda},
\end{equation*}
that is, for every $j\ge j_l^*:=\max\bigl\{0,\bigl\lceil\log_{1/\gamma}\frac{l_{\max}}{\beta\hat\lambda}\bigr\rceil\bigr\}$. Hence both conditions hold for every $j\ge j^*:=\max\{j_\rho^*,j_l^*\}$.
\end{proof}

\begin{remark}
    The integer $j^*$ of Proposition \ref{prop:interval} does not depend on $k$ and on $\epsilon$. Indeed, by Lemma~\ref{lem:acceptance_region}, $\hat\rho$ is proportional to $\epsilon$ {and $\sqrt{n}$, namely} {$$\hat\rho=\hat c\frac{\epsilon}{\sqrt{n}} \qquad \text{with}\qquad \hat c:=\frac{2\delta}{L(1+\alpha \delta)},$$} and {$h_0\le \frac{C\epsilon}{\sqrt{n}}$} by \eqref{eq:bound_h0}. Therefore $\epsilon$ {and $\sqrt{n}$} cancel out in the ratio $h_0/\hat\rho\le C/\hat c$, and $j_\rho^*$ is thus defined by constants independent of $\epsilon$ {and $n$}. Since the same trivially holds for $j_l^*$, we can finally conclude the same for $j^*$.
\end{remark}

\begin{corollary}
\label{corollary:uniform_lower_bound_step}
Let $\epsilon>0$. Then, for every iteration $k$ in Algorithm \ref{alg:PAFiD-LS} satisfying $\|p_\alpha(x_k)\|>\epsilon$, the inner loop terminates after at most $j^*$ iterations. 
As a consequence, for all these iterations there exists $\lambda^*>0$, independent of $k$, such that
\begin{equation}\label{eq:lambda_star}
    \lambda_k\ge\lambda^*>0,
\end{equation}
i.e., the stepsizes have a positive uniform lower bound.
\end{corollary}

\begin{proof}
Let $k$ be any outer iteration such that $\|p_\alpha(x_k)\|>\epsilon$. By Proposition~\ref{prop:interval}, if the line search has not succeeded earlier, at the $j^*$-th inner iteration, we have $\rho_{j^*}\le \hat{\rho}$ and $l_{j^*}\le \beta \hat\lambda$. By the instructions of the algorithm, the trial stepsizes always have the form $\beta^q\lambda_\text{start}$, for $q=0,1,\ldots$; hence, one step of this form certainly belongs to the interval $[\beta\hat\lambda,\hat\lambda]\subseteq [l_{j^*},\hat\lambda]$:  it is therefore considered during the line search and, by Lemma~\ref{lem:acceptance_region}, consequently accepted. 

Then, in iteration $k$ the line search succeeds at some inner iteration $j_k\le j^*$, that is, after at most $j^*$ failures, and at that inner iteration the threshold satisfies
$$l_{j_k}\geq l_{\min}\gamma^{j_k}\ge l_{\min}\gamma^{j^*}:=\lambda^*.$$ 
The accepted stepsize $\lambda_k$ hence satisfies 
$$\lambda_k\ge l_{j_k}\ge \lambda^*,$$ 
with a lower bound that does not depend on $k$.  
\end{proof}
\begin{remark}
    Note that the lower bound on the stepsize resulting from the above corollary, given by $\lambda^* = l_{\min}\gamma^{j^*}$, is also independent of $\epsilon$ and $n$, as both $l_{\min}$ and $j^*$ are independent of those values.
\end{remark}

\begin{theorem}\label{thm:complexity}
Let the sequence $\{x_k\}$ be generated by Algorithm \ref{alg:PAFiD-LS}. Then, for every $\epsilon>0$, the algorithm requires at most
\begin{equation*}
    K_\epsilon=\mathcal{O}(\epsilon^{-2})
\end{equation*}
iterations to generate an iterate $x_k$ satisfying $\|p_\alpha(x_k)\|\leq\epsilon$. 
\end{theorem}

\begin{proof}
Let $K$ be any finite integer satisfying $K\le K_\epsilon$ and let $k<K$. By definition of $K_\epsilon$,
\begin{equation*}
\|p_\alpha(x_k)\|>\epsilon>0 ,
\end{equation*}
so $x_k$ is not stationary. Hence iteration $k$ is well defined and it ends with an accepted stepsize $\lambda_k\ge\lambda^*$ by Corollary \ref{corollary:uniform_lower_bound_step}.
Let $\rho_k$ denote the discretization step used at the successful attempt of iteration $k$, let $d_k$ be the corresponding finite-difference approximation of $\nabla f(x_k)$, and set $p_k:=p_\alpha(x_k;d_k)$. By the nonexpansiveness of the proximal operator and Lemma~\ref{lemma:fd_error}, $\|p_\alpha(x_k)-p_k\|\le\alpha M\rho_k$ and by Proposition~\ref{prop:critical_ensures}, $\rho_k\le c_r\|p_k\|$. Therefore
\begin{equation}\label{eq:true_vs_approx_k}
\epsilon<\|p_\alpha(x_k)\|\le\|p_k\|+\alpha M\rho_k\le(1+\alpha Mc_r)\|p_k\|,
\end{equation}
so that 
\begin{equation*}
\|p_k\|>\frac{\epsilon}{1+\alpha Mc_r}=\frac{\epsilon}{1+\frac{\alpha Lc'}{2}}=\frac{2\epsilon}{2+\alpha Lc'},
\end{equation*}
where we used $M=\frac{L\sqrt n}{2}$ and $c_r=\frac{c'}{\sqrt n}$.
By the Armijo condition and $\lambda_k\ge\lambda^*$ in \eqref{eq:lambda_star},
\begin{equation*}
F(x_k)-F(x_{k+1})\ge\sigma\lambda_k\|p_k\|^2>\frac{4\sigma\lambda^*}{(2+\alpha Lc')^2}\,\epsilon^2 .
\end{equation*}
Summing over $k=0,\dots,K-1$, the left-hand side telescopes,
\begin{equation*}
F(x_0)-F(x_K)>K\,\frac{4\sigma\lambda^*}{(2+\alpha Lc')^2}\,\epsilon^2 .
\end{equation*}
Since $F(x_K)\ge F^*$ by Assumption~\ref{ass:bounded}, we obtain
\begin{equation*}
K<\frac{(2+\alpha Lc')^2\bigl(F(x_0)-F^*\bigr)}{4\sigma\lambda^*}\,\epsilon^{-2}.
\end{equation*}
This holds for every finite $K\le K_\epsilon$, and the right-hand side does not depend on $K$.
Hence $K_\epsilon$ is finite and satisfies the stated bound.

\end{proof}

We now analyze the cost in terms of function evaluation. First, we bound the number of function evaluations needed in  Algorithm \ref{alg:refinement}.

\begin{lemma}\label{lem:ref_evaluations}
Let $\epsilon>0$ and consider the iterations $k$ of Algorithm~\ref{alg:PAFiD-LS} such that $\|p_\alpha(x_k)\|>\epsilon$. Then the refinement step (Algorithm~\ref{alg:refinement}) performs at most
\begin{equation*}
N_\text{ref}:=\max\Bigl\{0,\Bigl\lceil\log_{1/\eta}\Bigl(\frac{C}{c'}+\frac{\alpha LC}{2}\Bigr)\Bigr\rceil\Bigr\}
\end{equation*}
reductions of $\rho$ in each iteration, and therefore spends at most $n\,N_\text{ref}$ evaluations of $f$ in each iteration. 
\end{lemma}

\begin{proof}
Fix an iteration $k$ such that $\|p_\alpha(x_k)\|>\epsilon$. The refinement step reduces $\rho$ only if $\rho>c_r\|p\|$, where $p=p_\alpha(x_k;d_\rho)$ is computed with the current $\rho$. By Lemma~\ref{lemma:fd_error} and the nonexpansiveness of the proximal operator, $\|p\|\ge\|p_\alpha(x_k)\|-\alpha M\rho$. Therefore a reduction requires
\begin{equation}\label{eq:theta_c}
\rho>\frac{c_r\|p_\alpha(x_k)\|}{1+\alpha Mc_r}>\frac{c_r\,\epsilon}{1+\alpha Mc_r}.
\end{equation}
The step $\rho$ starts at $h_k\le h_0$, is never increased and is multiplied by $\eta$ at each reduction, so after $s$ reductions it satisfies $\rho\le h_0\eta^s\le\frac{C\epsilon}{\sqrt n}\eta^s$ by \eqref{eq:bound_h0}.
Hence a reduction occurring after $s$ previous reductions requires
\begin{equation*}
\frac{C\epsilon}{\sqrt n}\,\eta^s>\frac{c_r\,\epsilon}{1+\alpha Mc_r}
\Longrightarrow
s<\log_{1/\eta}\frac{(1+\alpha Mc_r)C}{c_r\sqrt n}.
\end{equation*}
Using $M=\frac{L\sqrt n}{2}$, we have
\begin{equation*}
\frac{(1+\alpha Mc_r)C}{c_r\sqrt n}=\frac{C}{c_r\sqrt n}+\frac{\alpha LC}{2} = \frac{C\sqrt{n}}{c'\sqrt n}+\frac{\alpha LC}{2}  =\frac{C}{c'}+\frac{\alpha LC}{2}.
\end{equation*}
Then Algorithm~\ref{alg:refinement} performs at most $N_\text{ref}$ reductions in iteration $k$.
After each reduction the gradient estimate is recomputed, which costs $n$ evaluations of $f$. Therefore these reductions cost at most $n\,N_\text{ref}$ evaluations in iteration $k$.
\end{proof}

Lemma~\ref{lem:ref_evaluations} shows that the number of reductions performed by the refinement step in each iteration is bounded by a constant $N_\text{ref}$ that depends neither on $\epsilon$ nor on $n$. The same holds for the line searches: since the maximum number of failures $j^*$ is independent of $\epsilon$ and $n$, so is the number of evaluations spent by the backtracking procedure in each iteration, as shown in the next lemma.

\begin{lemma}\label{lem:failed_evaluations}
Let $\epsilon>0$ and let $k$ be an iteration of Algorithm~\ref{alg:PAFiD-LS} such that $\|p_\alpha(x_k)\|>\epsilon$. Let $j^*$ denote the maximum number of failures in such an iteration, given by Proposition~\ref{prop:interval}. Then the line searches performed in iteration $k$ require at most
\begin{equation*}
N_\text{ls}:=(j^*+1)\left(1+\max\Bigl\{0,\ \log_{1/\beta}\frac{\lambda_0}{l_{\min}}\Bigr\}+\frac{j^*}{2}\log_{1/\beta}\frac1\gamma\right)
\end{equation*}
evaluations of $f$.
\end{lemma}

\begin{proof}
    At a generic iteration $k$ such that $\|p_\alpha(x_k)\|>\epsilon$, we know by Proposition \ref{prop:interval} that the number of inner iterations is bounded by $j^*$. In each inner iteration, the number of backtracks of the line search is bounded above by the number of step contractions needed to drive the starting stepsize, bounded above by the value $\lambda_0$, below the value $l_j$. Each tested stepsize such that $\lambda\ge l_j$ requires one evaluation of $f$. At a generic inner iteration $j$, this number of contractions is hence bounded by
    \begin{align*}
        n_\text{back}^{k,j}& \le \max\{0,\lceil\log_{1/\beta}\frac{\lambda_0}{l_j}\rceil\}\\& \leq \max\{0,\lceil\log_{1/\beta}\frac{\lambda_0}{l_{\min}\gamma^j}\rceil\}\\& = \max\{0,\lceil\log_{1/\beta}\frac{\lambda_0}{l_{\min}}+\log_{1/\beta}\frac{1}{\gamma^j}\rceil\}\\&= \max\{0,\lceil\log_{1/\beta}\frac{\lambda_0}{l_{\min}}+j\log_{1/\beta}\frac{1}{\gamma}\rceil\}\\&= \lceil\log_{1/\beta}\frac{\lambda_0}{l_{\min}}+j\log_{1/\beta}\frac{1}{\gamma}\rceil,
    \end{align*}
    where the last step comes from the fact that $\lambda_0\ge l_{\min}$ and $\gamma<1$. 
    Summing for $j=0,\ldots,j^*$, we get the bound for the total number of backtracks:
    \begin{align*}
        n_\text{back}^{k}&\le \sum_{j=0}^{j^*}\lceil\log_{1/\beta}\frac{\lambda_0}{l_{\min}}+j\log_{1/\beta}\frac{1}{\gamma}\rceil\\&\le \sum_{j=0}^{j^*}\lceil\log_{1/\beta}\frac{\lambda_0}{l_{\min}}\rceil+\lceil j\log_{1/\beta}\frac{1}{\gamma}\rceil\\&=(j^*+1)\lceil\log_{1/\beta}\frac{\lambda_0}{l_{\min}}\rceil+\sum_{j=0}^{j^*}\lceil j\log_{1/\beta}\frac{1}{\gamma}\rceil\\&\le (j^*+1)\lceil\log_{1/\beta}\frac{\lambda_0}{l_{\min}}\rceil+\sum_{j=0}^{j^*}(j\log_{1/\beta}\frac{1}{\gamma}+1)\\&=(j^*+1)\lceil\log_{1/\beta}\frac{\lambda_0}{l_{\min}}\rceil+j^*+1+\sum_{j=0}^{j^*}(j\log_{1/\beta}\frac{1}{\gamma})\\&=(j^*+1)(1+\lceil\log_{1/\beta}\frac{\lambda_0}{l_{\min}}\rceil)+\log_{1/\beta}\frac{1}{\gamma}\sum_{j=0}^{j^*}j\\&=(j^*+1)(1+\lceil\log_{1/\beta}\frac{\lambda_0}{l_{\min}}\rceil)+\log_{1/\beta}\frac{1}{\gamma}(j^*(j^*+1)/2)\\&=(j^*+1)\left((1+\lceil\log_{1/\beta}\frac{\lambda_0}{l_{\min}}\rceil)+\frac{j^*}{2}\log_{1/\beta}\frac{1}{\gamma}\right).
    \end{align*}
\end{proof}

\begin{theorem}\label{thm:evaluations}
Let the assumptions of Theorem~\ref{thm:complexity} hold. Then, for every $\epsilon>0$, Algorithm~\ref{alg:PAFiD-LS} requires at most
\begin{equation*}
    F_\epsilon=\mathcal{O}(n\epsilon^{-2})
\end{equation*}
evaluations of $f$ to generate an iterate $x_k$ satisfying $\|p_\alpha(x_k)\|\leq\epsilon$.
\end{theorem}

\begin{proof}
By Theorem~\ref{thm:complexity}, an iterate satisfying $\|p_\alpha(x_k)\|\le\epsilon$ is generated within $K_\epsilon=\mathcal O(\epsilon^{-2})$ iterations, where the constant depends neither on $\epsilon$ nor on $n$. We therefore count the evaluations of $f$ performed in the iterations $k=0,\dots,K_\epsilon-1$, in addition to the evaluation of $f(x_0)$. By Corollary~\ref{corollary:uniform_lower_bound_step}, each of these iterations contains at most $j^*$ failures, and therefore at most $j^*+1$ inner iterations.

We now count all the evaluations performed in a single iteration $k$:
\begin{itemize}
    \item \emph{Finite-difference gradients.} Each inner iteration starts with the computation of a finite-difference gradient, which costs $n$ evaluations. Their cost is at most $(j^*+1)\,n$.
    \item \emph{Refinement step.} By Lemma~\ref{lem:ref_evaluations}, the reductions of the discretization step performed by the refinement step cost at most $n\,N_\text{ref}$ evaluations.
    \item \emph{Line searches.} By Lemma~\ref{lem:failed_evaluations}, the line searches cost at most $N_\text{ls}$ evaluations.
\end{itemize}
Adding these contributions, we obtain
\begin{equation*}
F_\epsilon\le 1+K_\epsilon\bigl((j^*+1+N_\text{ref})\,n+N_\text{ls}\bigr).
\end{equation*}
The quantities $j^*$, $N_\text{ref}$ and $N_\text{ls}$ depend neither on $\epsilon$ nor on $n$, while $K_\epsilon=\mathcal O(\epsilon^{-2})$ with a constant independent of $n$. Hence every term on the right-hand side is $\mathcal O(n\epsilon^{-2})$, which proves that $F_\epsilon=\mathcal O(n\epsilon^{-2})$.
\end{proof}

\section{Numerical results}\label{sec:num_exp}

In this section, we assess the numerical performance of the proposed \textsc{PAFiD-LS} algorithm on a benchmark of composite optimization problems, in which a smooth term is combined with a nonsmooth convex regularizer. The experiments are designed to evaluate the effectiveness and robustness of the method, and to quantify the benefit of exploiting the composite structure of the objective in a derivative-free context. All the codes were written in Python~3.14.6. The test problems were accessed through PyCUTEst~1.8.2, while \textsc{NOMAD}~4.6.0 was employed through its Python interface, version~2.2. The experiments were carried out on a machine equipped with an Intel Core~7 240H processor (16 cores) and 16~GB of RAM, running Ubuntu~26.04~LTS. The algorithm code, together with that concerning the experiments, is available at \url{https://github.com/ElisaTras/PAFiD_LS}.
 
As a reference method, we consider \textsc{NOMAD}~\cite{NOMAD}, a widely used derivative-free optimization solver based on the mesh adaptive direct search (MADS) framework. In contrast to \textsc{PAFiD-LS}, \textsc{NOMAD} does not exploit the composite structure of the objective and treats the entire function $F$ as a black-box. The comparison is therefore between a structure-exploiting approach, which handles the smooth and proximable components separately, and a general-purpose derivative-free method that operates directly on the full objective. To ensure a fair comparison with \textsc{PAFiD-LS}, we restrict \textsc{NOMAD} to the poll step of the MADS algorithm, without exploiting search strategies or surrogate models. Since in the derivative-free setting the computational cost is dominated by the evaluations of the objective, we adopt the number of evaluations of $F$ as the primary measure of computational effort; for \textsc{PAFiD-LS} this figure comprises both the evaluations required by the finite-difference approximations and those performed along the line search phase.
 
The smooth terms are taken from the CUTEst collection~\cite{CUTEst}. We select $25$ unconstrained problems, reported in Table~\ref{tab:cutest}, with dimension $n$ ranging from $10$ to $25$. For every instance, the starting point $x_0$ is the default one provided by CUTEst for the corresponding smooth term.

\begin{table}
\tbl{Smooth terms $f$ selected from the CUTEst collection.}
{\begin{tabular}{lc@{\qquad\qquad}lc}
\toprule
Problem & $n$ & Problem & $n$ \\
\midrule
\texttt{DQDRTIC}    & 10 & \texttt{ARGLINA}    & 10 \\
\texttt{HILBERTA}   & 10 & \texttt{DQRTIC}     & 10 \\
\texttt{DIXON3DQ}   & 10 & \texttt{SPARSQUR}   & 10 \\
\texttt{VARDIM}     & 10 & \texttt{CRAGGLVY}   & 10 \\
\texttt{STRTCHDV}   & 10 & \texttt{TQUARTIC}   & 10 \\
\texttt{PENALTY1}   & 10 & \texttt{PENALTY2}   & 10 \\
\texttt{DIXMAANB}   & 15 & \texttt{DIXMAANA1}  & 15 \\
\texttt{OSCIGRAD}   & 15 & \texttt{POWELLSG}   & 16 \\
\texttt{FMINSURF}   & 16 & \texttt{POWER}      & 20 \\
\texttt{TRIDIA}     & 20 & \texttt{NONDIA}     & 20 \\
\texttt{NCB20B}     & 21 & \texttt{VANDANMSLS} & 22 \\
\texttt{QUARTC}     & 25 & \texttt{CHNRSNBM}   & 25 \\
\texttt{CHNROSNB}   & 25 & & \\
\bottomrule
\end{tabular}}
\label{tab:cutest}
\end{table}

Each smooth term is combined with three convex regularizers, namely
\begin{equation}\label{eq:regularizers}
    g_1(x) = \|x\|_1, \qquad
    g_2(x) = \|x\|_\infty, \qquad
    g_3(x) = \sum_{i=1}^n \operatorname{hub}_{\delta}(x_i),
\end{equation}
where $\operatorname{hub}_{\delta}$ denotes the Huber function of parameter $\delta=1$. The proximal operator of each of the functions in \eqref{eq:regularizers} is available in closed form. For every pair $(f,g)$ we consider three values of the weight of the nonsmooth term, $\mu\in\{0.1,\,1,\,10\}$, so as to cover regimes in which the smooth and the nonsmooth part alternately dominate the objective. The resulting benchmark consists of $25\times3\times3 = 225$ instances.

In all the experiments, the proximal step of Algorithm~\ref{alg:PAFiD-LS} is set to $\alpha=1$. In the line search, the sufficient decrease parameter is set to $\sigma=10^{-4}$ and the reduction factor for the stepsize is set to $\beta=0.5$. We set $l_{\max}=10^{-6}$ and $l_{\min}=10^{-12}$, and at each iteration, the lower threshold on the stepsize is initialized as $l_0=l_{\max}$. It is then reduced by the factor $\gamma=0.5$ after each failure of the line search. At the first inner iteration, the initial trial stepsize is chosen as $\lambda = \max\{l_j,\,l_{\min},\,\min\{\lambda_0,\omega\lambda_{k-1}\}\}$, with $\lambda_0=1$ and $\omega=4$, to take advantage of the stepsize accepted in the previous iteration. After each failure of the line search, it is reset to $\lambda_0$.
For the finite-difference approximation, the initial discretization step is set to $h_0=C\epsilon/\sqrt n$, with $C=10$ and $\epsilon=10^{-5}$, and then it is reduced by the factor $\eta=0.5$ both in the refinement step and after each failure of the line search. The constant of the refinement step in Algorithm~\ref{alg:refinement} is set to $c_r=c'/\sqrt n$, with $c'=10^{-2}$. Concerning the sequence $\{h_k\}$, for which Algorithm~\ref{alg:PAFiD-LS} only prescribes condition~\eqref{eq:h_cond}, we adopt the simplest admissible rule $h_{k+1} = \rho_k$, where $\rho_k$ denotes the discretization step accepted at iteration $k$. 

\textsc{PAFiD-LS} terminates when the stationarity measure satisfies $\|p_k\| \le 10^{-5}$ or when the budget of function evaluations, fixed to $10^{4}$ evaluations of $f$ for all the instances, is exhausted. For \textsc{NOMAD}, the same budget is imposed on the number of black-box evaluations, and the solver is otherwise stopped by its own internal criteria. \textsc{NOMAD} is run with poll directions of type \texttt{ORTHO 2N} and with the evaluation queue sorted according to the last successful direction (\texttt{DIR\_LAST\_SUCCESS}), all the remaining options being left at their default values.
 
The two methods are compared by means of the data and performance profiles introduced in~\cite{MoreWild2009} and \cite{Dolan2002} respectively. 
In both profiles, a problem is considered solved by a solver with accuracy level $\tau>0$ as soon as the solver generates a point $x$ satisfying the convergence test of~\cite{MoreWild2009},
\begin{equation*}
F(x_0)-F(x)\ge(1-\tau)\bigl(F(x_0)-F_L\bigr),
\end{equation*}
where $x_0$ is the common starting point and $F_L$ is the smallest objective value obtained by any of the solvers within the budget. Each solver is run until its own stopping criterion is satisfied or the budget is exhausted, and the test is then checked a posteriori along the sequence of evaluated points.
For a fixed $\tau$, the data profile of a solver reports the fraction of problems it solves within $\kappa$ simplex gradient evaluations, $n+1$ function evaluations being required for each simplex gradient, and thus measures the efficiency of the solver against a dimension-independent budget. The performance profile reports instead the fraction of problems solved within $\alpha$ times the number of function evaluations required by the best solver on the same problem, and therefore measures relative efficiency. In both cases the uppermost curve corresponds to the better performance.

\begin{figure}
\centering
\subfloat[$\tau = 10^{-2}$]{%
\includegraphics[width=0.48\linewidth]{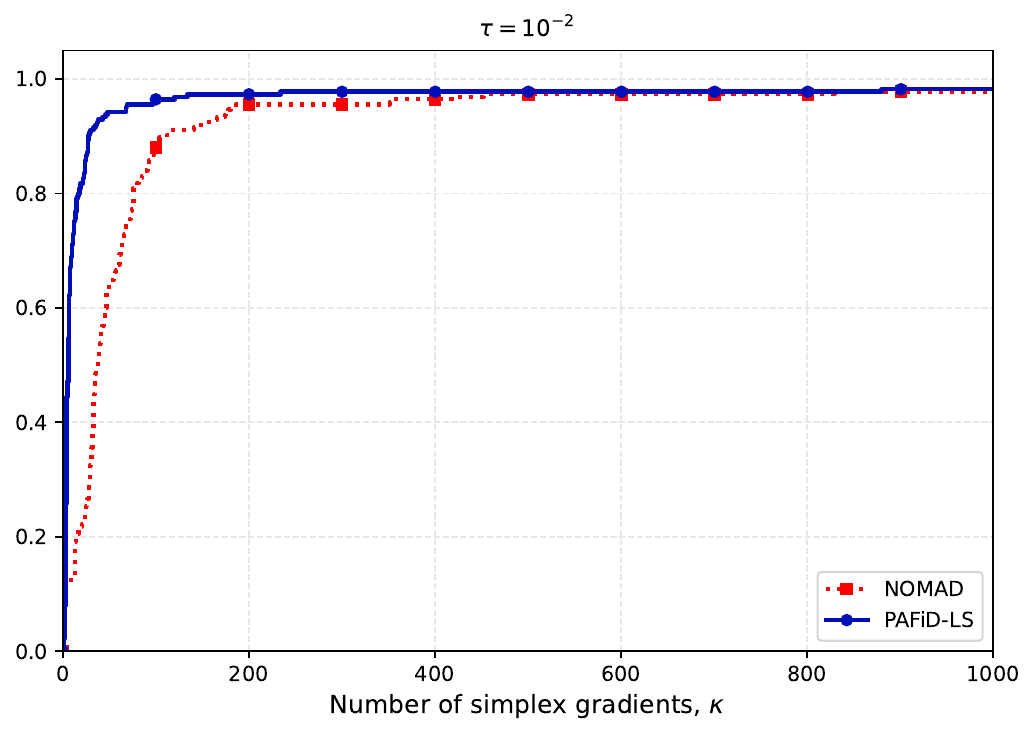}}\hfill
\subfloat[$\tau = 10^{-4}$]{%
\includegraphics[width=0.48\linewidth]{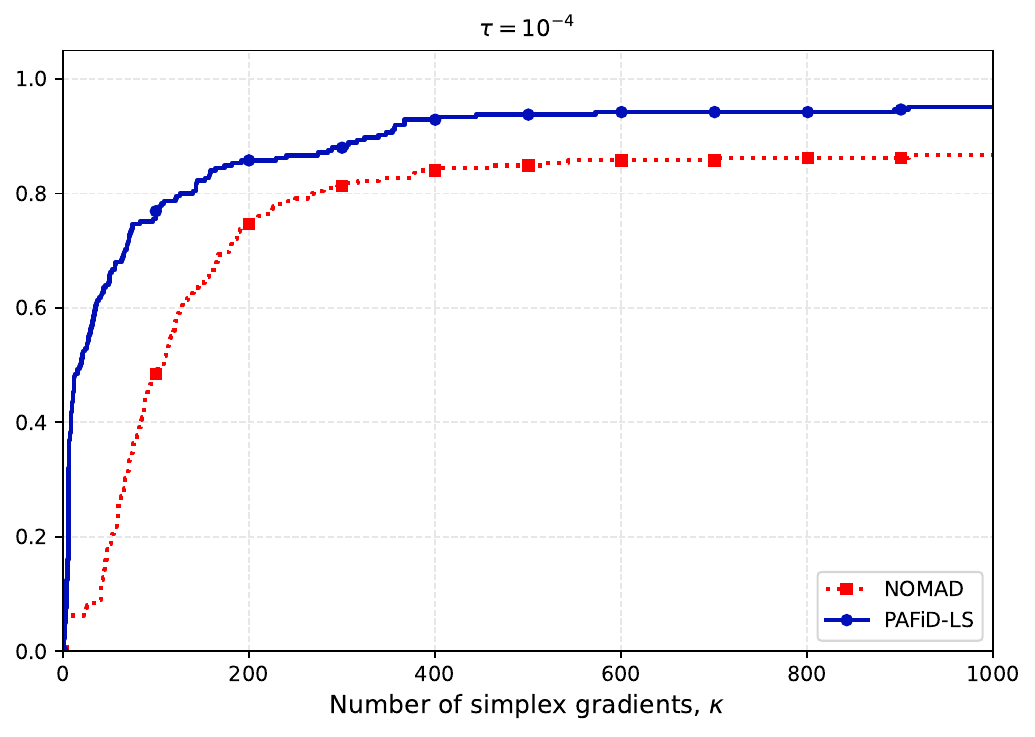}}\\
\subfloat[$\tau = 10^{-6}$]{%
\includegraphics[width=0.48\linewidth]{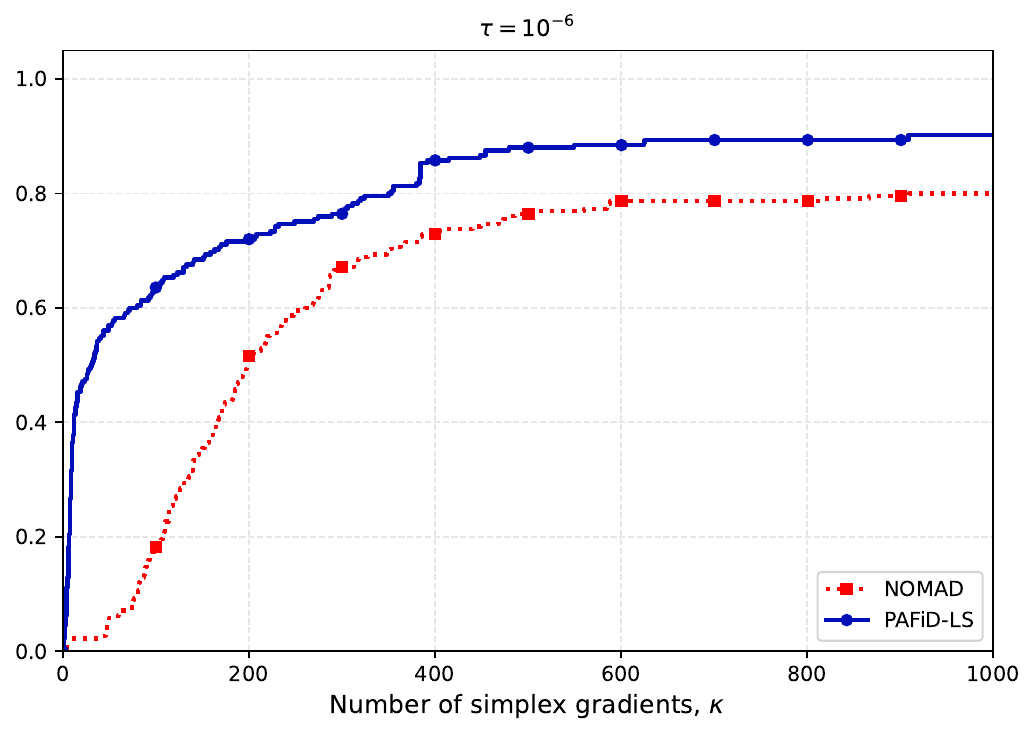}}\hfill
\subfloat[$\tau = 10^{-8}$]{%
\includegraphics[width=0.48\linewidth]{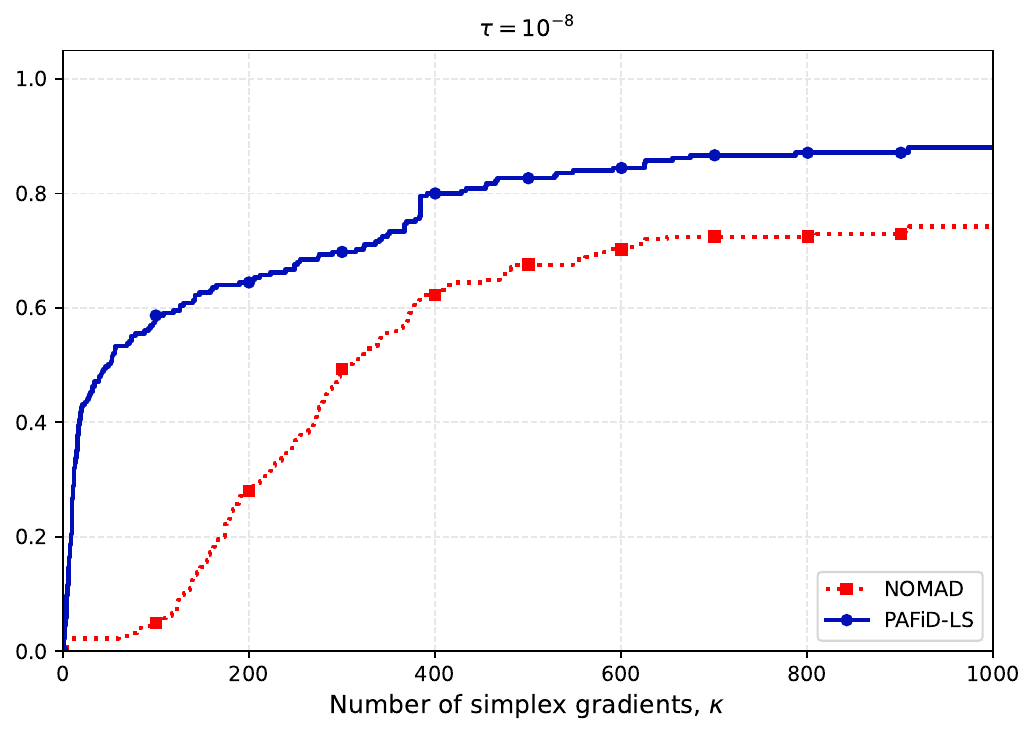}}
\caption{Data profiles obtained by \textsc{PAFiD-LS} and \textsc{NOMAD} on the whole benchmark, for accuracy levels $\tau \in \{10^{-2}, 10^{-4}, 10^{-6}, 10^{-8}\}$.}
\label{fig:RESULTS_dp}
\end{figure}

\begin{figure}
\centering
\subfloat[$\tau = 10^{-2}$]{%
\includegraphics[width=0.48\linewidth]{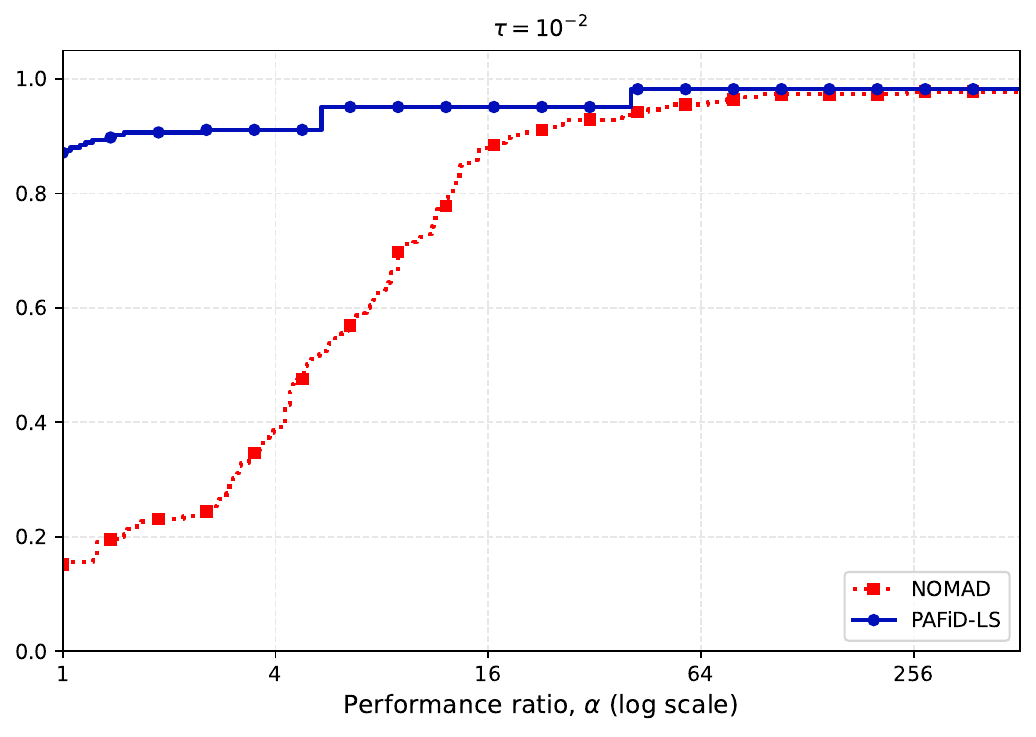}}\hfill
\subfloat[$\tau = 10^{-4}$]{%
\includegraphics[width=0.48\linewidth]{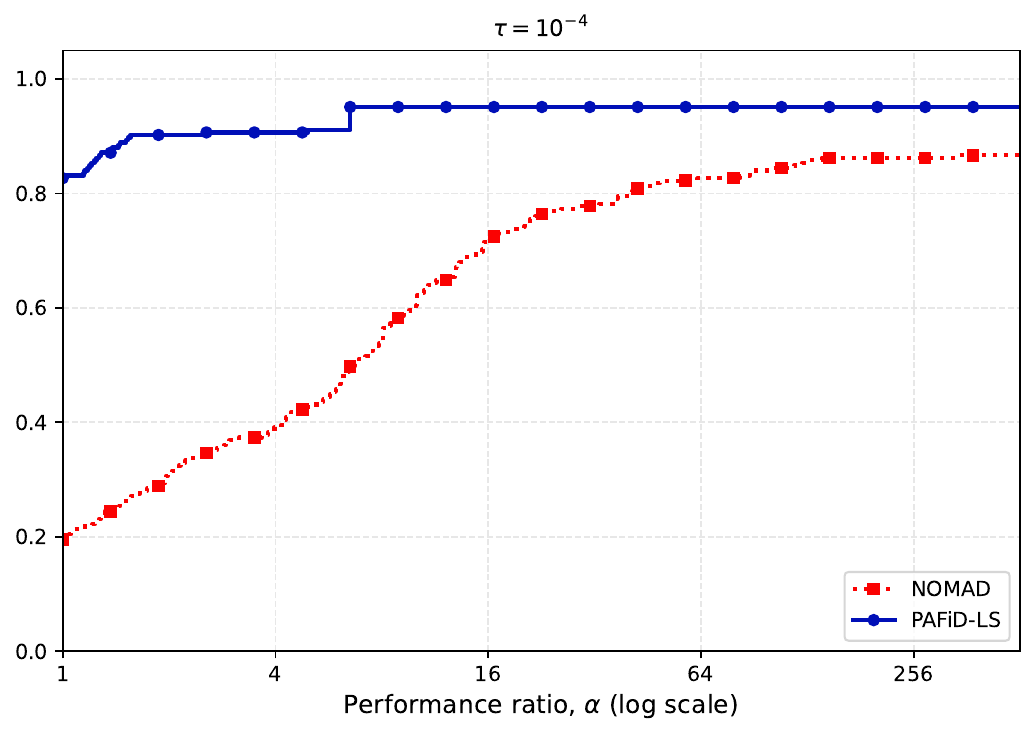}}\\
\subfloat[$\tau = 10^{-6}$]{%
\includegraphics[width=0.48\linewidth]{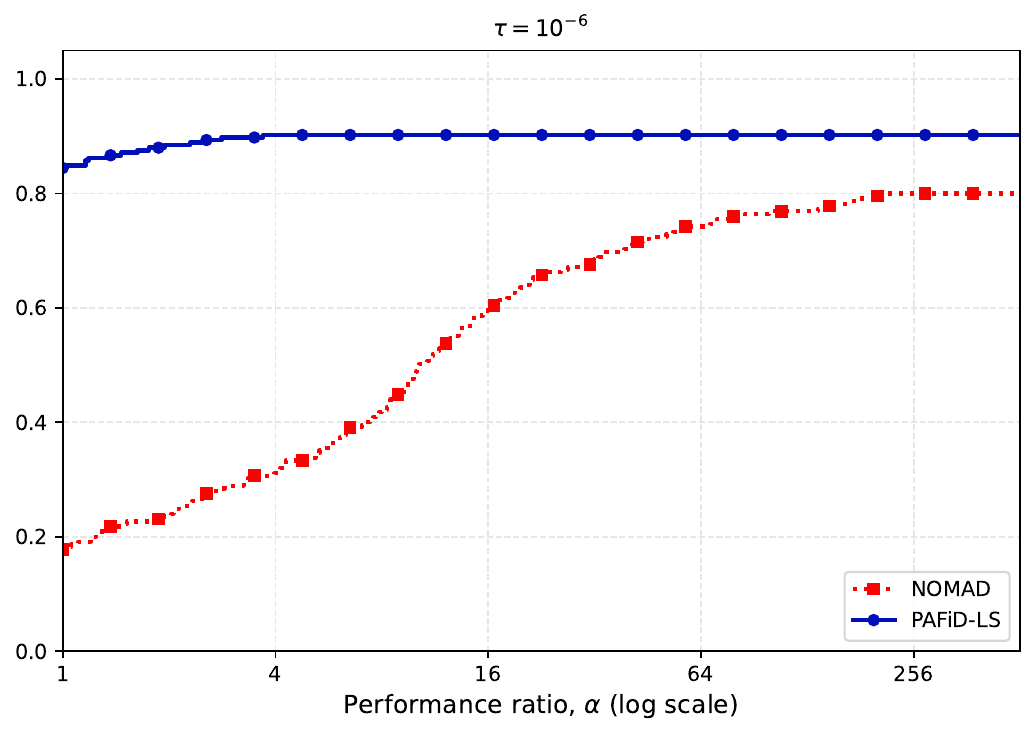}}\hfill
\subfloat[$\tau = 10^{-8}$]{%
\includegraphics[width=0.48\linewidth]{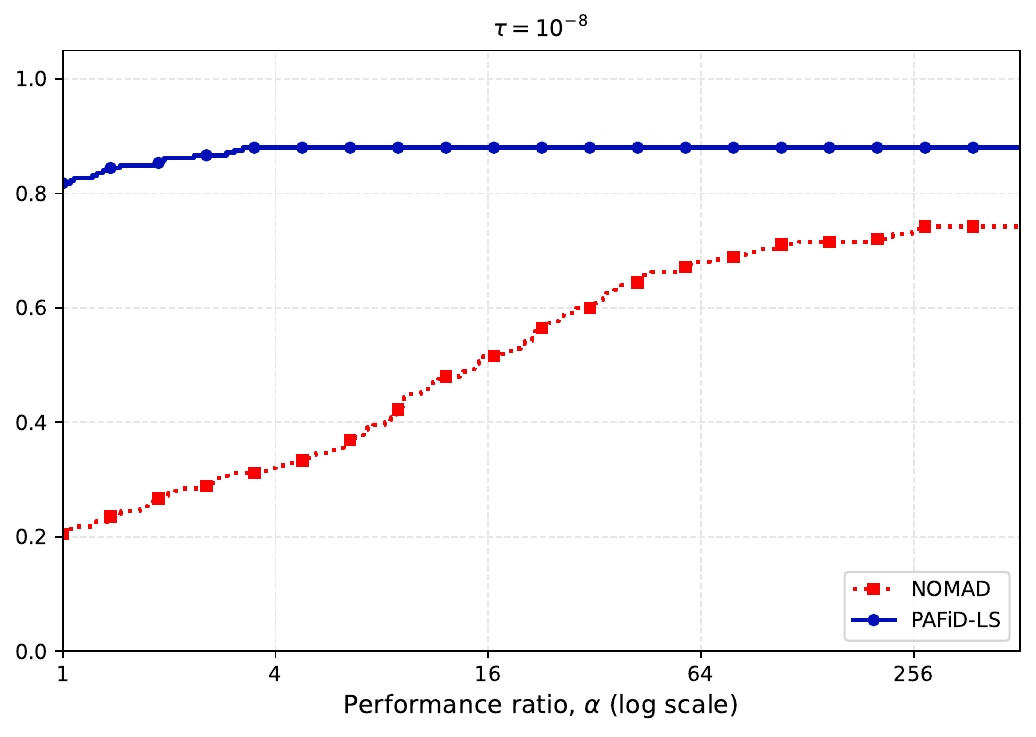}}
\caption{Performance profiles obtained by \textsc{PAFiD-LS} and \textsc{NOMAD} on the whole benchmark, for accuracy levels $\tau \in \{10^{-2}, 10^{-4}, 10^{-6}, 10^{-8}\}$.}
\label{fig:RESULTS_pp}
\end{figure}
 
Figures~\ref{fig:RESULTS_dp} and~\ref{fig:RESULTS_pp} display, respectively, the data and the performance profiles of \textsc{PAFiD-LS} and \textsc{NOMAD} on the whole benchmark, for the four accuracy levels $\tau\in\{10^{-2},10^{-4},10^{-6},10^{-8}\}$. Reporting several values of $\tau$ makes it possible to distinguish between the behaviour of the methods during the early phase, when a rapid reduction of the objective function is aimed for, and their asymptotic behaviour, when high solution accuracy is required.
The results show a consistent advantage of \textsc{PAFiD-LS} over \textsc{NOMAD} across all accuracy levels and throughout the entire budget range. 
 
The data profiles in Figure~\ref{fig:RESULTS_dp} reveal that \textsc{PAFiD-LS} is faster in the early phase of the optimization. Already within the first few simplex gradient evaluations it solves a large fraction of the benchmark, whereas \textsc{NOMAD} requires a significantly larger budget to reach comparable fractions. This gap in the early behaviour persists across all four accuracy levels and widens as $\tau$ decreases. This pattern suggests that exploiting the structure of the objective becomes increasingly beneficial as higher accuracy is required, because the adaptive management of the finite-difference step allows the gradient approximation to remain accurate in a neighbourhood of the solution, a regime in which a black-box approach provides no such guarantee.
 
The performance profiles in Figure~\ref{fig:RESULTS_pp} provide a comparison that is consistent with the trends observed in the data profiles. At every accuracy level, \textsc{PAFiD-LS} is the best solver on a large majority of the instances already at the first value of $\alpha$, meaning that on most problems it reaches the target accuracy with fewer function evaluations than \textsc{NOMAD}. The profile of \textsc{PAFiD-LS} saturates quickly and remains stable as $\tau$ varies, indicating robustness across problem types and regularizers. The profile of \textsc{NOMAD}, by contrast, starts much lower and rises only gradually, reflecting that on the problems it does solve, it typically requires a larger number of evaluations; moreover, its saturation level deteriorates progressively as $\tau$ decreases, confirming that the relative disadvantage of the black-box approach is most pronounced in the high-accuracy regime.

\section{Conclusion}\label{sec:conclusion}
In this work, we considered optimization problems in which the gradient of the smooth component is not available, while the proximal operator of the nonsmooth component can be evaluated. We proposed an algorithmic framework that combines finite-difference approximations of the gradient of the smooth component with a proximal gradient step and an Armijo-type line search.
A key feature of the framework is the coupling between the discretization step and the line search. 
Moreover, the framework highlights the need for different strategies to manage the discretization stepsize used in gradient approximation depending on the theoretical goal. For asymptotic convergence, the initial discretization step must converge to zero along the iterations. For the complexity analysis, it is not required to vanish, but must be related to the target accuracy $\epsilon$. Under this condition, we proved that the method requires at most $\mathcal{O}(n\epsilon^{-2})$ function evaluations. In both cases, the theoretical analysis could not be obtained by simply adapting existing results.
Finally, the numerical experiments showed the advantages of the proposed approach over a general-purpose derivative-free method for nonsmooth optimization, thereby highlighting the importance of designing tailored algorithms that exploit the structure of the objective function. A natural direction for future work is to extend the method and its analysis to the case where the function values are affected by noise.

\section*{Disclosure statement}
The authors report there are no competing interests to declare. 

\section*{Code availability statement}
The full code of the experiments presented in this paper was made available for review. The implementation code of the \textsc{PAFiD-LS} algorithm proposed in this paper can be found at \url{https://github.com/ElisaTras/PAFiD_LS}.

\bibliographystyle{tfs}
\bibliography{references}

\end{document}